\documentclass[11pt,letterpaper,reqno]{amsart}
\usepackage[T1]{fontenc}
\usepackage{lmodern}
\usepackage{amsmath,amssymb,amsthm,microtype}
\usepackage[hmargin=1.02in,vmargin=0.92in]{geometry}
\usepackage{xcolor}
\usepackage[colorlinks=true,linkcolor=blue!45!black,citecolor=blue!45!black,urlcolor=blue!45!black]{hyperref}
\hypersetup{pdftitle={Hardness of deciding flag f-vectors of balanced polytopes}}
\newtheorem{theorem}{Theorem}[section]
\newtheorem{lemma}[theorem]{Lemma}
\newtheorem{proposition}[theorem]{Proposition}
\theoremstyle{remark}

\newcommand{\N}{\mathbb{N}_0}
\newcommand{\cc}{\mathbf c}
\newcommand{\dd}{\mathbf d}
\newcommand{\Div}{\textup{\textsc{Divisor}}}
\newcommand{\NP}{\mathsf{NP}}
\title[Hardness of deciding flag $f$-vectors of balanced polytopes]{Hardness of deciding flag $f$-vectors of balanced polytopes}
\author{Eran Nevo}
\address{The Hebrew University of Jerusalem,
Jerusalem, Israel and Institute of Mathematics, Universidad de Valladolid, Valladolid, Spain}
\email{nevo@math.huji.ac.il}
\date{}
\begin{document}
\begin{abstract}
For every fixed $d\ge4$, we give a polynomial-time reduction from \Div\ to recognition of the flag $f$-vectors of balanced simplicial $d$-polytopes,  
where 
the entries are given in binary. 
The same complexity lower bound holds for recognizing the $cd$-indices of regular CW $(d-1)$-spheres and of rank-$(d+1)$ Gorenstein* posets. 
A polylogarithmic bound on gaps between consecutive primes would imply NP-hardness of all three recognition problems under deterministic reductions.
\end{abstract}
\maketitle

\section{Introduction}
Given a vector of nonnegative integers in binary, can one decide efficiently whether it is the $f$-vector of a $d$-polytope, recording its number of faces in each dimension?   

For simplicial polytopes the $g$-theorem \cite{BL,Stanley}, which characterizes the $f$-vectors of simplicial polytopes, in fact gives a polynomial-time recognition algorithm for every fixed $d$, as noted in \cite{Yardsticks}. 
For general polytopes,  hardness results for partial face data were obtained in \cite{Embedding} when the dimension grows. In this paper the dimension is fixed,  
the polytope is simplicial and balanced, and
the input is a candidate flag $f$-vector specifying the number of faces with each prescribed set of colors.
Strong restrictions  are known on these flag $f$-vectors, e.g. Juhnke-Murai generalized lower bounds~\cite[Theorem 1.4]{JKM}, and Murai-Tam upper bounds~\cite[Corollary 3.3]{MT}. Nonetheless, we will show hardness of their recognition.

A simplicial $d$-polytope is \emph{balanced} if its vertices admit a proper coloring by $[d]=\{1,\ldots,d\}$, namely a coloring where vertices of each edge get distinct colors. For such a coloring write $f_S$ for the number of boundary faces whose set of vertex colors is exactly $S$, with $f_\varnothing=1$. The \emph{flag $f$-vector} of the colored boundary is $(f_S)_{S\subseteq[d]}$; see e.g. %
\cite{BFS}. Note that for a balanced polytope, being pure and strongly connected, the coloring is unique up to permutation of the colors, hence its flag $f$-vector is unique up to permutation of $[d]$.
It is known that for fixed $d$, given an input integer vector $f=(f_S)_{S\subseteq[d]}$, one can decide whether it is the flag $f$-vector of a balanced simplicial $d$-polytope: e.g. by constructing all potential $d$-colored complexes for $f$ and checking polytopality for the resulting vertex-facet incidences using the existential theory of the reals.   
Can one decide it efficiently? 
Frohmader~\cite{Froh} gave a 
nontrivial
recognition algorithm for the flag $f$-vectors of three-colored simplicial complexes, which is not efficient in the bit length of the input.
For the subclass of balanced simplicial $3$-polytopes, there is an algorithm that recognizes their flag $f$-vectors and runs in linear time in the bit length: indeed, the vertex color classes, up to permutation of the colors are characterized in \cite[Theorem 3]{AlmonteGervacioNatalio2019} (invoking Steinitz’s theorem to pass from maximal planar graphs to simplicial 3-polytope) 
by $2\le f_{\{1\}}\le f_{\{2\}}\le f_{\{3\}}\le f_{\{1\}}+f_{\{2\}}-2$, and they determine the other flag numbers by $f_{\emptyset}=1$ and $f_{\{1,2\}}=f_{\{1,3\}}=f_{\{2,3\}}=\frac{1}{2}f_{\{1,2,3\}}=(f_{\{1\}}+f_{\{2\}}+f_{\{3\}})-2$; the last equality follows from Euler's formula.
We will show that recognition is hard in dimension $\ge 4$.  

Following Sudan \cite[p.~12]{Sudan} 
we let \Div\ denote the following decision problem. 

\Div: given integers $1\le L\le U\le N$ in binary, does $N$ have a divisor in the interval $[L,U]$? 

All numerical inputs below are also encoded in binary. A polynomial-time reduction from a decision problem $X$ to a decision problem $Y$ is a map $g$ computable in deterministic polynomial time such that $x\in X$ if and only if $g(x)\in Y$, see e.g. \cite[Definition~2.7]{AB}. We call $Y$ \emph{\Div-hard} if there is such a reduction from \Div\ to $Y$.

\begin{theorem}\label{th:main}
Fix $d\ge4$. It is \Div-hard to decide whether a given vector $(f_S)_{S\subseteq[d]}$ is the flag $f$-vector of a balanced simplicial $d$-polytope.
\end{theorem}
For a graded Eulerian poset of rank $d+1$, its \emph{cd-index}, discovered by Fine, is a homogeneous polynomial in non-commuting variables $\cc$ (of degree 1) and $\dd$ (of degree 2) which records its number of chains %
in each prescribed subset of proper ranks; see Bayer and Klapper~\cite{BK}. 
\begin{theorem}\label{rem:indices}
For every fixed $d\ge4$, it is \Div-hard to decide whether a given 
homogeneous 
$cd$-polynomial 
of degree $d$ 
is the $cd$-index of (i) a regular CW $(d-1)$-sphere, or 
of (ii) a Gorenstein* poset of rank $d+1$. 
\end{theorem}
Thus, for regular CW spheres, recognizing the full vector of rank-selected chain counts is DIVISOR-hard. In contrast, recognizing their ordinary $f$-vectors takes polynomial time by Bayer’s characterization~\cite[Theorem 5]{Bayer1988}.

Both theorems follow from the hardness theorem below for the numerical characterization by Murai and Nevo \cite{MN} for cd-indices of Gorenstein* posets of rank five; it  
establishes a DIVISOR-hardness lower bound for the recognition problem posed in \cite[Problem~3.2]{Yardsticks}. 
We denote the coefficient of a cd-word $w$ by $[w]$.
In rank five there are five $cd$-words: the leading coefficient $[\cc^4]=1$, and fixing $[\cc\dd\cc]=1$ leaves just three integers, denoted $[\dd\cc^2]=A, [\cc^2\dd]=C, [\dd^2]=D$ . 

\begin{theorem}\label{th:mn}
The $[\cc\dd\cc]=1$ case of the Murai--Nevo characterization \cite[Theorem 1.1]{MN} is \Div-hard. More precisely, given $A,C,D\in\N$, it is \Div-hard to decide whether there exist $a=(a_1,a_2,a_3),c=(c_1,c_2,c_3)\in\N^3$ satisfying
\begin{equation}\label{eq:criterion}
 \sum_{i=1}^3 a_i=A,\qquad \sum_{i=1}^3 c_i=C,\qquad
 \sum_{i=1}^3 a_i c_i=AC-D.
\end{equation}
\end{theorem}
Here and later we denote $\N=\{0,1,2,\ldots\}$.

Cramér's conjectured bound $p_{n+1}-p_n=O((\log p_n)^2)$ for consecutive primes \cite{Cramer} implies that all the decision problems above are NP-hard under deterministic polynomial-time reductions. In fact it suffices that, for some fixed $K>0$, the interval $[x,x+(\log x)^K]$ contain a prime for every sufficiently large $x$, see e.g. \cite{Embedding,Shor} for more details. 
For completeness, the appendix gives the number-theoretic argument.
Unconditionally, the same NP-hardness conclusion holds under zero-error randomized reductions of expected polynomial running time. The rank-five problem in Theorem~\ref{th:mn} belongs to $\NP$, so it is NP-complete under the respective reductions. 

\textbf{Related work.}
Very recently Pak~\cite{Pak:overrated} proved NP-hardness for Euclidean shortest paths on boundaries of rational 4-polytopes.
Nguyen and Pak~\cite[Theorem~1.2]{NguyenPak} showed that an NP-complete arithmetic decision problem by Manders–Adleman~\cite{MandersAdleman}
can be encoded in a certain lattice-point count of translates of a rational 
6-polytope. 
Here we encode DIVISOR in the flag \(f\)-vectors of  balanced simplicial polytopes of fixed dimension.
In~\cite[Problem 1.5]{Yardsticks} the author asked whether recognition of face vectors of $d$-polytopes can be done efficiently; this is open for every fixed $d\ge 4$.
In dimension $4$, all possible pairs of face numbers coordinates $(f_i,f_j)$ are characterized, by works of Gr\"unbaum \cite[\S10.4]{Grunbaum}, Barnette and Reay \cite{BarnetteReay}, and Barnette \cite{Barnette}. 
The criteria, including the corrected edge--ridge criterion (see also \cite{HZ}), appear together in \cite[Theorems~2.1--2.4]{SjobergZiegler}. Writing $f_{03}$ for the number of incident vertex--facet pairs, Sj\"oberg and Ziegler \cite[Theorem~2.5]{SjobergZiegler} also characterized $(f_0,f_{03})$ and hence, by polarity, $(f_3,f_{03})$. Each of these characterizations easily yields a deterministic polynomial-time recognition algorithm, in the binary length of the two entries. Nonetheless, we expect hardness of recognition for the full $f$-vectors and flag vectors of $4$-polytopes.

\textbf{Outline.} In Section~\ref{sec:prelim} we recall the $cd$-index and the numerical characterization in \cite{MN} of flag $f$-vectors of Gorenstein$^*$ posets of rank 5 and of regular CW $3$-spheres. 
We prove Theorem~\ref{th:mn} in Section~\ref{sec:arithmetic} and Theorems~\ref{th:main} and~\ref{rem:indices} in Section~\ref{sec:geom}. Concluding remarks are given in Section~\ref{sec:conclude}.
For completeness, 
in the Appendix we include the folklore hardness results on \Div.

\section{Preliminaries}\label{sec:prelim}
\subsection*{The \texorpdfstring{$cd$}{cd}-index}
Let $P$ be a finite graded poset with a minimum $\hat{0}$ of rank zero and a maximum $\hat{1}$ of rank $d+1$. The order complex of its proper part has as faces the chains of proper elements of $P$, namely chains in the induced poset $P\setminus\{\hat{0},\hat{1}\}$. Ranks give a proper coloring by $[d]$. The poset is \emph{Gorenstein*} over $\mathbb Q$ if this order complex is a rational homology sphere, meaning that the link of every face, including the empty face, has the reduced rational homology of the sphere of the corresponding dimension. The augmented face poset of a finite regular CW decomposition of $S^{d-1}$ is an example.

Let $f_S$ count chains of proper elements with rank set $S\subseteq[d]$ and write $f_\varnothing=1$. Define
\[
 h_S=\sum_{T\subseteq S}(-1)^{|S|-|T|} f_T,\qquad
 \Psi_P(a,b)=\sum_{S\subseteq[d]} h_S u_S ,
\]
where $u_S$ is the word of length $d$ with $b$ in positions in $S$ and $a$ elsewhere. For example, for $d=3$ and $S=\{1,3\}$ we have $u_S=bab$.
For a Gorenstein* poset, $\Psi_P$ has a unique expression $\Phi_P$ in the noncommuting letters $\cc=a+b$ and $\dd=ab+ba$, of degrees one and two resp. \cite{BK}.
This is Fine's $cd$-index. Expanding and using $f_S=\sum_{T\subseteq S}h_T$ recovers every flag number. At fixed rank the change of coordinates 
between the flag $f$-vector and the $cd$-index
has polynomial bit cost.

\subsection*{The 
characterization
for rank-five Gorenstein$^*$ posets.}
A candidate $cd$-index for $d=4$ has the form
\begin{equation}\label{eq:index}
\Phi=\cc^4+A\dd\cc^2+J\cc\dd\cc+C\cc^2\dd+D\dd^2,\qquad A,J,C,D\in\N .
\end{equation}
Murai and Nevo \cite[Theorem~1.1]{MN} proved that $\Phi$ is realizable by a rank-five Gorenstein* poset precisely under the following condition: For $J=0$ the condition is $D=AC$. For $J=1$ it is feasibility of \eqref{eq:criterion}. For $J\ge2$ it is $D\le AC$. The same characterization holds for regular CW $3$-spheres, %
as the proof of \cite[Theorem~1.1]{MN} shows.
In the $J=1$ case the six entries of the two triples are a certificate of polynomial bit length, as they lie between zero and $A$ or $C$. Hence recognition in this case is in $\NP$.

\subsection*{\texorpdfstring{Flag $f$-numbers when $[\cc\dd\cc]=1$}{Flag f-numbers when [cdc]=1}}
There is an explicit formula for the flag $f$-vector passed from Theorem~\ref{th:mn} to Theorem~\ref{th:main}: For $S\subseteq[4]$, put $k=|S|$ and $k_{i,j}=|S\cap\{i,j\}|$. Then \eqref{eq:index} with $J=1$ gives
\begin{equation}\label{eq:flags}
 f_S=2^k
    +A k_{1,2}2^{k-k_{1,2}}+k_{2,3}2^{k-k_{2,3}}
    +C k_{3,4}2^{k-k_{3,4}}+D k_{1,2}k_{3,4}.
\end{equation}
Indeed, $f_S$ sums the coefficients of all $ab$-words with $b$ only in positions belonging to $S$. A $\cc$ in such a position contributes two choices. A $\dd$ occupying positions $i$ and $i+1$ must place precisely one $b$ there and thus contributes $k_{i,i+1}$ choices.
Also, clearlt we have
\begin{equation}\label{eq:colored}
 f_{\{1,2\}}=2f_{\{2\}},\qquad f_{\{3,4\}}=2f_{\{3\}} .
\end{equation}
For a regular CW $3$-sphere we record cell dimension, which is one less than its rank in the face poset: write $f_i$ for its number of $i$-dimensional cells and $f_{03}$ for its number of incident vertex--facet pairs. On these entries we have, by (\ref{eq:flags}), 
\begin{equation}\label{eq:cw}
 (f_0,f_1,f_2,f_3)=(A+2,A+3,C+3,C+2),\qquad
 f_{03}=4+2A+2C+D.
\end{equation}
Thus, 
the three counts $f_0,f_3,f_{03}$ recover the entire $cd$-index when $f_1=f_0+1$, since 
$f_1-f_0=J$. Every 
vector $(v,v+1,w+1,w)$ with $v,w\ge2$ is attainable as an ordinary $f$-vector 
of a regular CW 3-sphere, by taking $a=(v-2,0,0)$ and $c=(w-2,0,0)$ in \eqref{eq:criterion}. 
Note that by \eqref{eq:cw} and Theorem~\ref{th:mn}, prescribing $f_{03}$ as well makes recognition of the flag $f$-vector \Div-hard.

\section{
Recognition when \texorpdfstring{$[\cc\dd\cc]=1$}{[cdc]=1}}\label{sec:arithmetic}
\begin{proof}[Proof of Theorem~\ref{th:mn}]
Each arrow below represents a polynomial time reduction, where the instance of the problem on the left has a solution if and only if the corresponding instance of the problem on the right has a solution.
\[
 \underbrace{(L,U,N)}_{\text{\Div}}
 \ \longrightarrow\
 \underbrace{(a,b,N)}_{\text{bounded factorization}}
 \ \longrightarrow\
 \underbrace{(r,t,T)}_{\text{dot product of pairs}}
 \ \longrightarrow\
 \underbrace{(A,C,D)}_{\text{$[\cc\dd\cc]=1$ case completion}} .
\]
\smallskip\noindent
First we recall the four problems:

$\Div$: given positive integers $L\le U\le N$, does $N$ have a divisor 
in 
$[L,U]$?\\
\emph{Bounded factorizations}: 
given positive integers $a,b,N$, does $N=xy$ for some integers $1\le x\le a$ and $1\le y\le b$?\\
\emph{Dot product of pairs}: given positive integers $r,t,T$ satisfying $T\le rt$, do there exist nonnegative integers $x_1,x_2,y_1,y_2$ satisfying the equalities $x_1+x_2=r,\  y_1+y_2=t,\ x_1y_1+x_2y_2=T$?\\
\emph{$[\cc\dd\cc]=1$ completion}:
given nonnegative integers $A,C,D$, do there exist 
nonnegative integers $a_1,a_2,a_3,c_1,c_2,c_3$ satisfying the system of equations (\ref{eq:criterion})?

\textbf{Reductions.} 
(i) From $\Div$ to bounded factorizations:
set $a=U$ and $b=\lfloor N/L\rfloor$. A divisor $x\in[L,U]$ gives $y=N/x\le b$. Conversely, $xy=N$ with $1\le x\le a$ and $1\le y\le b$ implies $x=N/y\ge L$. %
\smallskip\noindent

(ii) From bounded factorization to dot product of pairs:
If $N > ab$ return a fixed No instance, say $(r,t,T) = (2,2,1)$. If $N\le ab$
put 
$r=2a,\ t=2b,\ T=2ab+2N$.
The dot product problem asks for two pairs of nonnegative integers with respective sums $r,t$ and dot product $T$. Such pairs have the form $(a+x,a-x)$ and $(b+y,b-y)$, where $|x|\le a$ and $|y|\le b$. Their dot product is $2ab+2xy$. Hence every solution $(x,y)$ to  bounded factorization yields the required two pairs, and conversely such two pairs give the factorization $|x||y|=N$. 

\smallskip\noindent
(iii) From dot product of pairs to $[\cc\dd\cc]=1$ completion: 
set
\begin{equation}\label{eq:encoding}
 A=16(r+t+1)^4,\qquad C=A+\sqrt A,\qquad
 D=Cr+At-rt-T .
\end{equation}
We may assume $N\le ab$, else bounded factorization has no solution, thus for $r=2a,\ t=2b, T=2ab+2N$ we have  %
$0\le rt+T\le 2rt <  \sqrt A$ as $\sqrt A=4(r+t+1)^2$. 
Since $1\le r<\sqrt A$, substitution in \eqref{eq:encoding} gives
\begin{equation}\label{eq:digits}
 0<D<A(r+t+1),\qquad
 \left\lceil\frac{D}{\sqrt A}\right\rceil=\sqrt A\,(r+t)+r .
\end{equation}
If the two pairs have sums $r,t$ and dot product $T$, prepend the entries $A-r$ and $C-t$, respectively. The resulting triples have sums $A,C$ and dot product $(A-r)(C-t)+T=AC-D$.

For the converse, suppose the triples $a=(a_1,a_2,a_3)$ and $c=(c_1,c_2,c_3)$ solve \eqref{eq:criterion}. Permute the coordinates of each triple using the same permutation so that $a_1$ is largest in $a$, and set $u=a_2+a_3$, $v=c_2+c_3$. 
We will be done once we show that $r=u, t=v$ and $T=a_2c_2+a_3c_3$.
Since $\sum_i a_i c_i\le a_1 C$, we have $Cu\le D$. Also, $D=\sum_{i\ne j}a_i c_j\ge a_1v=(A-u)v$. By \eqref{eq:digits}, these estimates give $u<r+t+1$ and then $v<2(r+t+1)$, since $A-u>A/2$. In particular
\[
 0\le uv+a_2c_2+a_3c_3\le2uv<4(r+t+1)^2=\sqrt A .
\]
We will use this estimate to give another expression for $\lceil D/\sqrt A\rceil$ using \eqref{eq:criterion}: 
\[
 D=AC-\langle a,c\rangle = A(u+v)+\sqrt A\,u-(uv+a_2c_2+a_3c_3),
\]
consequently $\lceil D/\sqrt A\rceil=\sqrt A\,(u+v)+u$. Compare this with \eqref{eq:digits}: since $0\le u,r<\sqrt A$, uniqueness of quotient and remainder when dividing $\lceil D/\sqrt A\rceil$ by $\sqrt A$  gives $r=u$ and $u+v=r+t$, hence $t=v$.
Substituting in the expression above for $D$
gives also $T=a_2c_2+a_3c_3$, as required.

\smallskip\noindent
\emph{Bit complexity along the reductions.}
The computation of $(A,C,D)$ as a function of $(L,U,N)$ 
uses a fixed number of integer operations, and all  intermediates in this composition and outputs have $O(\log(N))$ bits ($N>1$).
Thus, the composition of these reductions 
takes deterministic polynomial time in the bit length; $O(\log(N)^2)$ bit operations suffice. %
\end{proof}

\section{From rank five to balanced polytopes}\label{sec:geom}
Bayer proved that the boundary of a simplicial polytope is the barycentric subdivision of a regular CW sphere if it admits a coloring whose flag numbers satisfy the generalized Dehn--Sommerville equations \cite[Theorem~1 and Corollary~2]{Bayer1988}. 
For a balanced rational homology 3-sphere, the two identities (\ref{eq:colored}) suffice to reconstruct a rank-five Gorenstein* poset with the prescribed rank coloring:

\begin{lemma}\label{lem:color}
Let $K$ be a balanced simplicial homology $3$-sphere satisfying \eqref{eq:colored}. Then $K$ is the order complex of the proper part of a rank-five Gorenstein* poset, with the prescribed colors as ranks.
\end{lemma}
\begin{proof}
The link of a color-$2$ vertex is a balanced homology $2$-sphere on colors $1,3,4$. Every edge on colors $3,4$ lies in two triangles, with distinct color-$1$ vertices. In particular there are at least two color-$1$ neighbors of each color-$2$ vertex; the first equality in \eqref{eq:colored} forces \emph{exactly} two at each vertex. 
Thus, the link of each color-$2$ vertex is the suspension with two color-$1$ vertices over an even cycle alternating between vertices of colors $3$ and $4$.  
Similarly, the link of each color-$3$ vertex is a suspension with its two color-$4$ neighbors 
over an even cycle of vertices of colors $1$ and $2$.

On the vertices of $K$, define $u<v$ if $uv$ is an edge and the color of $u$ is smaller than the color of $v$. For two successive relations $u<v<w$ the middle color is $2$ or $3$. In the link of $v$, one of $u,w$ is a suspension vertex and the other is in the base cycle. Hence $uvw$ is a triangle in $K$ and $u<w$. Thus the relation $<$ is a strict partial order, and moreover every three-element chain is a face of $K$. In a four-element chain $x_1<x_2<x_3<x_4$, the triangle $x_2x_3x_4$ gives an edge $x_3x_4$ in the base cycle of the link of $x_2$. Joining that edge with the suspension vertex $x_1$ gives a tetrahedron. Every chain is therefore a face of $K$, and clearly every face forms a chain w.r.t. $<$. By purity of $K$ every maximal chain uses all four colors. Adjoining a minimum and a maximum gives a graded poset of rank five, which is  Gorenstein* as its proper-part order complex is the homology sphere $K$.
\end{proof}

\begin{proof}[Proof of Theorem~\ref{th:main}]
First take $d=4$. Given the candidate $cd$-polynomial  \eqref{eq:index} with $J=1$, use \eqref{eq:flags} to output its sixteen flag numbers. Suppose a balanced simplicial homology $3$-sphere has this flag $f$-vector. It satisfies \eqref{eq:colored}, so Lemma~\ref{lem:color} gives a rank-five Gorenstein* poset whose order complex is the given balanced homology $3$-sphere, with precisely the prescribed rank coloring. Its flag numbers determine its $cd$-index, which must therefore be the one we started with. 
This implication applies in particular to a balanced simplicial $4$-polytope boundary.

Conversely, whenever \eqref{eq:criterion} is feasible, 
\cite[proof of Theorem~1.1(ii) and Remark~4.5]{MN}
constructs a realizing poset whose order complex is polytopal. 
Indeed, in this case their initial order complex is the double suspension over a hexagon, which is the boundary of a simplicial $4$-polytope. Each unzipping of the poset gives two stellar edge subdivisions of its order complex \cite[Proposition~2.5(3)]{MN}. Each edge subdivision preserves polytopality,
by placing the new vertex beyond  
all facets containing the subdivided edge and beneath every other facet.  
The final order complex, colored by ranks, therefore gives a balanced simplicial $4$-polytope boundary with the required flag $f$-vector. 

This proves the reduction in dimension four and also proves $\Div$-hardness for balanced simplicial homology $3$-spheres, by Theorem~\ref{th:mn}.

To pass from dimension $k$ to $k+1$, introduce the new color $k+1$ and prescribe the new flag $f$-vector $(f'_T)_{T\subseteq [k+1]}$ from the old flag $f$-vector $(f_S)_{S\subseteq [k]}$ by
\begin{equation}\label{eq:suspension}
 f'_S=f_S,\qquad f'_{S\cup\{k+1\}}=2f_S\qquad(\text{for all }S\subseteq[k]).
\end{equation}
Given a realizing $k$-polytope for $(f_S)_{S\subseteq [k]}$, its bipyramid realizes $(f'_T)_{T\subseteq [k+1]}$ when both apexes have the new color $k+1$. 
Conversely, a balanced $(k+1)$-polytope with flag $f$-vector as above has \emph{exactly} two vertices of the new color $k+1$. 
Hence the subcomplex on the old colors $[k]$ is the link of either such color-$(k+1)$ vertex. It is the boundary of a vertex figure, hence the boundary of a balanced $k$-polytope realizing $(f_S)_{S\subseteq [k]}$ above. Iterating from dimension four proves the theorem. For fixed $d$ all the transformations 
between flag $f$-vectors and $cd$-index 
have polynomial bit cost.
\end{proof}

\begin{proof}[Proof of Theorem~\ref{rem:indices}]
In degree four the assertion is Theorem~\ref{th:mn} and the Murai--Nevo characterization~\cite[Theorem 1.1]{MN}. In each subsequent degree map $\Phi$ to $\Phi\cc$. Since $\cc=a+b$, its flag numbers are exactly those in \eqref{eq:suspension}. Given a Gorenstein* realization of $\Phi$, delete its maximum, place two incomparable elements above all remaining elements, and adjoin a new maximum. Its proper-part order complex is a suspension, and the new $cd$-index is $\Phi\cc$ by the flag count, equivalently by the poset join formula, see e.g. \cite[Lemma~3.1]{MN}. For a regular CW $(k-1)$-sphere, attach two closed $k$-balls along that sphere as their common boundary. This gives a regular CW $k$-sphere with the same extended flag numbers from the old ones as in the poset case.

Conversely, suppose a rank-$(k+2)$ Gorenstein* poset realizes $\Phi\cc$. Its proper-part order complex is a balanced homology $k$-sphere with exactly two vertices of rank $k+1$. 
Again, the extension count from (\ref{eq:suspension}) identifies 
the subcomplex on the old ranks with the link of either rank-$(k+1)$ element, denoted  $z$. Then $[\widehat0,z]$ is a rank-$(k+1)$ Gorenstein* realization of $\Phi$:
the order complex of its proper part is this link, and its flag numbers are the old ones.
For a regular CW $k$-sphere, the same interval is the augmented face poset of the boundary of the closed cell $z$. Its boundary is a regular CW $(k-1)$-sphere. Iterating gives the claimed reduction via $\Phi\mapsto\Phi\cc^{d-4}$.
\end{proof}

\textbf{Remark.} As a consequence, a deterministic polynomial-time algorithm for any of the three recognition problems in Theorems~\ref{th:main} and~\ref{rem:indices} would yield one for integer factorization. Indeed, 
a polynomial-time algorithm for \Div \ yields a polynomial-time algorithm for integer factorization,
which is known and easy:  
for $N\ge4$, query the interval $[2,\lfloor\sqrt N\rfloor]$ to test for a proper divisor. When one exists, binary search 
the least $U$ such that $[2,U]$ contains a divisor, in $O(\log N)$ queries. This least divisor is prime. Divide by it, and repeat $O(\log N)$ times to factorize $N$. An $O((\log N)^2)$ bound on the total number of queries follows. 
Thus, this is a polynomial-time Turing reduction from integer factorization to DIVISOR.

\section{Concluding remarks}\label{sec:conclude}
An immediate challenge is to strengthen Theorems~\ref{th:main} and~\ref{rem:indices} from \Div-hardness to unconditional NP-hardness.
Reductions from other problems, even if just conjectured to be NP-hard, would also be interesting.

Our initial motivation was to prove hardness results for deciding $f$-vectors and flag vectors (rank-selected chain counts) of general $d$-polytopes, for every fixed $d\ge 4$. As mentioned, these problems are still open.

\appendix
\section{The complexity of \texorpdfstring{\Div}{DIVISOR}}
\label{sec:divisor-appendix}

We 
recall 
the complexity lower bound on \Div. For background on the randomized reduction see the historical notes of
Arora and Barak \cite[p.63]{AB}, who credit Alon and Kilian (personal communication). Below we essentially follow Shor's 
answer in \cite{Shor}.

\begin{proposition}\label{prop:divisor}
The 
decision problem \Div\ is NP-hard under zero-error
randomized reductions of expected polynomial running time (in the bit length of the input).

Further, if there are constants $C,c>0$ such that, for
every sufficiently large $x$, the interval $[x,x+C(\log x)^c]$ contains
a prime,  then \Div\ is NP-hard under deterministic
polynomial-time reductions.
\end{proposition}
The proof below of this folklore result is given for completeness.
\begin{proof}
We reduce from the \emph{exact-cardinality} version of \textsc{Subset Sum}.
An instance consists of nonnegative integers $a_1,\ldots,a_m$, a target
$S$, and a cardinality $k$. The question is whether exactly $k$ of the
$a_i$'s sum to $S$. For its NP-hardness, 
start with an ordinary
\textsc{Subset Sum} instance on $n\ge1$ 
items $a_i$ (\textsc{Knapsack} in Karp's original formulation~\cite{Karp1972}), which is NP-complete, see e.g.~\cite[Theorem 34.15]{CLRS2009}.
Now 
append $n$ zeros and set
$k=n$ to obtain the exact-cardinality version~\cite{GJ}. 
We now describe the reduction to \Div.
We may thus assume $1\le k<m$ and
$0\le S\le\sum_i a_i$, as an input with a target $S$ outside that range has
a negative answer and thus can be sent to $(L,U,N)=(2,3,7)$ where no divisor exists.

Let $W=1+m+\sum_i a_i$. Choose the integer
$B=\max\{B_0,16W\}$, where $B_0$ is a sufficiently large absolute
integer, to be specified by the asymptotic estimates below. Set $X=B^{12}$ and $x_i=X+X^{3/4} a_i$.

For each $i$ choose a prime $p_i\in[x_i,x_i+X^{2/3}]$.
Here $X\le x_i\le 2X$, and, for all sufficiently large $B$,
$X^{2/3}\ge(2X)^{3/5}$. 
By Huxley's prime number theorem in short intervals
\cite{Huxley} (see also \cite[Ch.~IV, \S3, p.~165]{Karatsuba1990}) applied with exponent $3/5=7/12+1/60$,
we have
$\gg X^{2/3}/\log X$ many primes in each interval $[x_i,x_i+X^{2/3}]$, uniformly in $i$;
here the constant $B_0$ is specified so that Huxley's result applies.
For each such interval $[x_i,x_i+X^{2/3}]$,
uniformly sample an integer from it and test primality deterministically in polynomial time~\cite{AKS}. This finds a
prime after $O(\log X)$ trials in expectation, always returning a
verified prime. Under the additional hypothesis on gaps between consecutive primes, one may instead test
consecutive integers beginning at $x_i$, and the first prime occurs after
$O((\log X)^c)$ trials, and lies in the prescribed interval after a
further fixed increase of $B_0$. In either construction all integers
used so far have $O(\log W+1)$ bits, where the implicit constant may depend on $B_0$.

The primes $p_i$ picked satisfy $p_i=X+X^{3/4}(a_i+\delta_i)$ with $0\le\delta_i\le1/B$. Denote $Y=X^{3/4}$.
We show that the following output 
\[
 N=\prod_{i=1}^{m}p_i,\qquad
 L=X^k+S X^{k-1}Y,\qquad
 U=\left\lfloor X^k+(S+\tfrac14)X^{k-1}Y\right\rfloor ,
\]
has the following property, as required:  for every subset $J\subseteq [m]$,
$P_J:=\prod_{i\in J}p_i\in [L,U]$ iff $|J|=k$ and $s_J:=\sum_{i\in J}a_i = S$; taking existence on both sides gives the required reduction.

Clearly $X^k\le L<U<2X^k<X^m<N<2X^m=2B^{12m}$.  
By unique factorization, every positive
divisor of $N$ is a product $P_J$
for some subset $J$ of the item indices,
including when primes occur with multiplicity.
If $P_J\in [L,U]$ then $|J|=k$, as  $X^{|J|}\le P_J<2X^{|J|}$ for every $J\subseteq [m]$. Now assume $|J|=k$. 
Clearly $P_J\in [L,U]$ occurs iff $0\le \frac{P_J-X^k}{X^{k-1}Y}-S\le \frac{1}{4}$.
Also
$0\le \frac{P_J-X^k}{X^{k-1}Y}-s_J$. We now show an upper bound $\frac{P_J-X^k}{X^{k-1}Y}-s_J<\frac{1}{4}$, which implies that $P_J\in [L,U]$ 
iff  $s_J=S$.   
Indeed, 
\begin{equation*}
\begin{aligned}
\frac{P_J-X^k}{X^{k-1}Y}-s_J=
X^{1/4}(-1+\prod_{i\in J}(1+X^{-1/4}(a_i+\delta_i))) - \sum_{i\in J}a_i &=\\
(\sum_{i\in J} \delta_i) + X^{-1/4}\sum_{i<j,\ i,j\in J} (a_i+\delta_i)(a_j+\delta_j)\prod_{l>j,\ l\in J}(1+X^{-1/4}(a_l+\delta_l))&\le\\
\frac{k}{B}+ X^{-1/4}\sum_{i<j,\ i,j\in J}2(a_i+\delta_i)(a_j+\delta_j)
\le \frac{k}{B}+ X^{-1/4}(\sum_{i\in J}(a_i+\delta_i))^2
    &\le \frac{k}{B}+\frac{W^2}{B^3}<1/4.  
\end{aligned}
\end{equation*}
The summation of products in the second line groups the terms of degree at least two according to their smallest two indices, when expanding the product.

The output has $O(m\log B)$ bits, both $m$ and $\log B$ are linear in the input size, and to form the
output
takes polynomial time. Every permissible choice
of the primes gives the same decision answer, so the randomized
reduction has zero error.
\end{proof}

\textbf{Acknowledgments.}
I've been thinking of these problems on-and-off since 2019.
I thank Sasha Barvinok, Gil Kalai, Igor Pak, Peter Sarnak and Avi Wigderson for helpful discussions of these problems along the years. I also thank the MIT math department for their hospitality.  

\textbf{Use of AI.}
ChatGPT Pro was used for proof discovery, initial writing and proofreading of the final version. 

\end{document}